\documentclass[a4paper,reqno]{amsart}
\usepackage{amsmath,amssymb,microtype}
\usepackage[hidelinks]{hyperref}

\newcommand{\thmref}[1]{\hyperref[#1]{Theorem~\ref*{#1}}}
\newcommand{\lemref}[1]{\hyperref[#1]{Lemma~\ref*{#1}}}
\newcommand{\corref}[1]{\hyperref[#1]{Corollary~\ref*{#1}}}
\newcommand{\propref}[1]{\hyperref[#1]{Proposition~\ref*{#1}}}
\newcommand{\vv}{\mathbf v}
\newcommand{\RR}{\mathcal R}
\newcommand{\PP}{\mathcal P}

\newtheorem{theorem}{Theorem}[section]
\newtheorem{lemma}[theorem]{Lemma}
\newtheorem{corollary}[theorem]{Corollary}
\newtheorem{proposition}[theorem]{Proposition}
\theoremstyle{remark}
\newtheorem{remark}[theorem]{Remark}
\newcommand{\R}{\mathbb R}
\renewcommand{\Re}{\mathrm{Re}}
\renewcommand{\Im}{\mathrm{Im}}
\newcommand{\bs}{\mathbf s}
\newcommand{\uu}{\mathbf u}

\title[Linear preservers of intervals]{Linear operators preserving polynomials\\
with all zeros in an interval}
\date{}
\author{Petter Br\"and\'en}
\address{Department of Mathematics, Royal Institute of Technology, SE-100 44 Stockholm,
Sweden}
\begin{document}
\begin{abstract}
We characterize the linear operators on real polynomials that
preserve the property of having all zeros in a given interval.
We prove that it suffices to consider polynomials with at most
three distinct zeros. For a half-line, two distinct zeros suffice.
For a compact interval we may restrict the zeros to the endpoints
and at most one interior point.
\end{abstract}

\maketitle

\tableofcontents
\thispagestyle{empty}
\section{Introduction}
In their celebrated 1914 paper in Crelle's Journal, P\'olya and
Schur~\cite{PS1914} characterized the linear operators on $\R[x]$
that are diagonal in the monomial basis and preserve real-rootedness.
Today, P\'olya--Schur theory concerns the classification of linear operators
preserving restrictions on the zeros of polynomials in one or several
variables, or on the zeros of entire functions. The subject has its
origins in the work of Jensen, Hermite, Laguerre, Hurwitz, P\'olya
and Schur.

Let $\Omega\subseteq\mathbb C$. We say that a linear operator $T$
\emph{preserves} $\Omega$ if, for every nonzero polynomial $f$ in
its domain with all its zeros in $\Omega$, either $T(f)\equiv0$
or all the zeros of $T(f)$ lie in $\Omega$. Craven and
Csordas~\cite[Problem~1.1]{CC2004} posed a version of this
classification problem in finite degree. See also
\cite[Problems~1 and~2]{BB}. In \cite{BB} Borcea and the author
characterized all linear operators on $\R[x]$ preserving
real-rootedness and all complex linear operators on $\mathbb C[x]$
preserving a closed circular domain or its boundary. In several
variables we characterized the linear operators preserving
nonvanishing on products of open circular domains~\cite{BBInvent}.
Chasse and the author~\cite{BC} subsequently characterized the
complex linear operators on $\mathbb C[x]$ preserving a closed strip.

In this paper we characterize all real linear operators on $\R[x]$
preserving a given half-line or bounded interval. This settles
cases~(d) and~(e) of \cite[Section~4]{BB} for real linear operators
and answers the question raised in
\cite[Problem~7.7.9, p.~459]{Branden2015} (Problem~2 in the preprint).
Throughout the paper we assume that intervals have nonempty
interior. An interval $I$ is \emph{proper} if $I\ne\R$.

Let $\R[x]_{\le m}$ denote the space of real polynomials of degree
at most $m$. For a linear operator $T$ on $\R[x]$ we apply the
criteria below to the restriction of $T$ to $\R[x]_{\le m}$ for
each $m$. To decide whether $T$ preserves an interval $I$, it
suffices to consider polynomials with all their
zeros in $I$ and \emph{at most three distinct zeros}. For proper
intervals this follows from \corref{thm:proper-target}{\rm(ii)},
which also shows that two distinct zeros suffice for a half-line.
For $I=\R$, \thmref{thm:three-zeros} gives an alternative to the
characterization of real-rootedness preservers due to Borcea and
the author~\cite[Theorem~2]{BB}.

More generally, we characterize the linear operators mapping
$\RR(I)$ into $\RR(\Omega)$ for a given $\Omega\subseteq\R$.
Here $\RR(\Omega)$ consists of the zero polynomial and the nonzero
real polynomials all of whose zeros lie in $\Omega$. We regard
the zero polynomial as real-rooted.

Let $T:\R[x]_{\le m}\to\R[x]$ be real linear. For $a<b$ and
$\Omega\subsetneq\R$ we prove in \thmref{thm:compact}{\rm(ii)} that
$T(f)\in\RR(\Omega)$ for every $f\in\RR([a,b])$ of degree $m$
if and only if this holds for the polynomials
\begin{equation}\label{eq:intro-products}
 (x-a)^i(x-b)^j(x-s)^k,\qquad s\in[a,b],\quad i+j+k=m.
\end{equation}
Here and below the exponents in the test polynomials are nonnegative
integers. Thus we need only consider polynomials with at most one
distinct zero in $(a,b)$. A linear fractional change of variables
gives the corresponding characterization for polynomials of degree
at most $m$ with all zeros in a closed half-line. See
\corref{cor:half}{\rm(ii)}.

For an interval $I$ and a compact interval $\Omega$,
Leake~\cite[Theorem~7.8]{Leake2022} characterized the operators
that preserve real-rootedness and map every polynomial of degree
$m$ with all zeros in $I$ to a nonzero polynomial of a prescribed
degree with all zeros in $\Omega$. For $I=[a,b]$,
\thmref{thm:compact}{\rm(ii)} dispenses with the assumption that
$T$ preserves real-rootedness and allows the images to vary in
degree or vanish identically.

In approximation theory, Iserles and N{\o}rsett~\cite{IN1987,IN1990}
used biorthogonal polynomials to construct linear transformations
mapping polynomials with zeros in one interval to polynomials with
zeros in another. See also Iserles and Saff~\cite{IS1989} and the
survey by Iserles, N{\o}rsett and Saff~\cite{INS1991}.

The half-line $(-\infty,0]$ is of particular interest in combinatorics
\cite{Stanley1989,Brenti1994,Branden2015}. By a theorem of Aissen,
Schoenberg and Whitney~\cite{ASW}, a nonzero finite sequence is a
P\'olya frequency sequence if and only if its generating polynomial
has nonnegative coefficients and only real zeros. Linear transformations
preserving this property were studied by Brenti~\cite{Brenti1989},
Wagner~\cite{Wagner1992} and the author~\cite{Branden2006}.
It follows from \corref{thm:finite-preserver} that a linear operator
$T:\R[x]_{\le m}\to\R[x]$ maps every real-rooted polynomial of
degree at most $m$ with nonnegative coefficients to a real-rooted
polynomial with nonnegative coefficients if and only if
\[
 T\bigl(x^k(x+s)^r\bigr)
\]
is real-rooted and has nonnegative coefficients for all $s\in\R_{\geq 0}$
and all nonnegative integers $k,r$ with $k+r\le m$.

In the proof of \thmref{thm:compact}{\rm(ii)} we consider the
zeros of $f$ as variables. The function
\[
 \Phi(\bs)=T\left(\prod_{i=1}^m(x-s_i)\right),
 \qquad \bs=(s_1,\ldots,s_m)\in[a,b]^m,
\]
is symmetric and, by linearity of $T$, affine linear in each
coordinate separately. The products in \eqref{eq:intro-products}
correspond precisely to the tuples for which all coordinates in
$(a,b)$ coincide. In Section~\ref{sec:multi} we vary two coordinates
at a time and study the remainder of $\Phi(\bs)$ upon division by
a quadratic. Applying \corref{cor:sign} to monic quadratics, we
recover the polynomial case of a theorem of Ait-Haddou and
Mazure~\cite[Theorem~3.1]{AitMazure2018} on constrained extrema
of symmetric multiaffine functions. Their theorem generalizes
a result of Hoeffding~\cite[Corollary~2.1]{Hoeffding1956}.

Prescribing a nonreal zero of $T(f)$ imposes at most two real
linear conditions on the coefficients of $f$. In the proofs of
Theorems~\ref{thm:compact}{\rm(iii)} and~\ref{thm:three-zeros} we
use this observation in an extremal argument related to the work
of Riener and Schabert~\cite{RS} on affine slices of the set of
monic real-rooted polynomials.

\section{Symmetric multiaffine functions on an interval}\label{sec:multi}

Let $I=[a,b]$ and let $n$ be a positive integer. Recall that a
function on $I^n$ is \emph{symmetric} if it is invariant under
permutations of the coordinates, and \emph{multiaffine} if it
is affine linear in each coordinate separately. Let
\[
 S_I=\{\bs=(s_1,\ldots,s_n)\in I^n:
          |\{s_1,\ldots,s_n\}\cap(a,b)|\le1\}.
\]
That is, $\bs\in S_I$ if and only if all the coordinates of $\bs$
that lie in $(a,b)$ are equal. Notice that $S_I$ is compact, being
a finite union of closed line segments.

\subsection{Multiaffine interpolation}
Since the change of variables $s_i=(1-u_i)a+u_i b$ maps
$[0,1]^n$ onto $I^n$ and $S_{[0,1]}$ onto $S_I$, we may assume
that $I=[0,1]$. Write $S=S_{[0,1]}$.

Let $\Phi:[0,1]^n\to\R[x]$ be symmetric and multiaffine.
For $0\le j\le n$, let $\vv_j$ be the vertex of $[0,1]^n$ whose
first $j$ coordinates are one and whose remaining coordinates are zero. Let
\[
 P_j=\Phi(\vv_j),\qquad J=\{j:0\le j\le n,\ P_j\not\equiv0\}.
\]
For $\uu=(u_1,\ldots,u_n)\in[0,1]^n$, let $w_j(\uu)$ be the
coefficient of $x^j$ in the polynomial
\[
 H_{\uu}(x)=\prod_{i=1}^n(1-u_i+u_i x)=\sum_{j=0}^n w_j(\uu)x^j.
\]
Expanding $\Phi(\uu)$ by affine linearity in each coordinate
and using symmetry, we obtain
\begin{equation}\label{eq:weights}
 \Phi(\uu)=\sum_{j=0}^n w_j(\uu)P_j.
\end{equation}
Indeed, the terms corresponding to vertices with exactly $j$
coordinates equal to one add up to $w_j(\uu)P_j$.
The weights $w_j(\uu)$ are nonnegative and sum to $H_{\uu}(1)=1$.
Moreover,
\begin{equation}\label{eq:support}
 w_j(\uu)>0\quad\Longleftrightarrow\quad
 |\{i:u_i=1\}|\le j\le|\{i:u_i>0\}|.
\end{equation}

Since $H_{\uu}$ has nonnegative coefficients and only real zeros,
the sequence $(w_j(\uu))_{j=0}^n$ is log-concave by Newton's
inequalities (see Stanley~\cite[Theorem~2]{Stanley1989}). In
particular, since the positive terms occur at consecutive indices,
\begin{equation}\label{eq:concavity}
 w_j(\uu)\ge w_i(\uu)^\theta w_k(\uu)^{1-\theta},
 \qquad \theta=\frac{k-j}{k-i},\quad 0\le i<j<k\le n.
\end{equation}
Indeed, we may assume that $w_i(\uu)w_k(\uu)>0$. By log-concavity,
\[
 \log w_{\ell+1}(\uu)-\log w_\ell(\uu)
\]
is nonincreasing for $i\le\ell<k$. Hence the point
$(j,\log w_j(\uu))$ lies on or
above the line segment joining $(i,\log w_i(\uu))$ and
$(k,\log w_k(\uu))$, which proves \eqref{eq:concavity}.

We shall use the following consequence of \eqref{eq:weights} several times.

\begin{lemma}\label{lem:segments}
Let $0\le k<\ell\le n$. For $0\le t\le1$ we have
$(1-t)\vv_k+t\vv_\ell\in S$ and
\[
 \Phi((1-t)\vv_k+t\vv_\ell)
 =\sum_{j=k}^\ell\binom{\ell-k}{j-k}(1-t)^{\ell-j}t^{j-k}P_j.
\]
In particular, if $k<\ell$ are consecutive in $J$, then every convex
combination of $P_k$ and $P_\ell$ is of the form
\[
 \frac{\Phi(\bs)}{\sum_{j\in J}w_j(\bs)}
\]
for some $\bs$ on the segment joining $\vv_k$ and $\vv_\ell$.
\end{lemma}

\begin{proof}
The tuple $\bs=(1-t)\vv_k+t\vv_\ell$ consists of $k$ ones,
$\ell-k$ copies of $t$ and $n-\ell$ zeros. Hence $\bs\in S$ and
$H_{\bs}(x)=x^k(1-t+tx)^{\ell-k}$, which gives the identity.
If $k<\ell$ are consecutive in $J$, the sum reduces to
$(1-t)^{\ell-k}P_k+t^{\ell-k}P_\ell$. Dividing by
$\sum_{j\in J}w_j(\bs)=(1-t)^{\ell-k}+t^{\ell-k}>0$ gives every
convex combination, since the resulting coefficient of $P_\ell$
varies continuously from $0$ to $1$.
\end{proof}

\subsection{Real and simple zeros}
Let $\RR=\RR(\R)$ and let $\mathbb H=\{z\in\mathbb C:\Im(z)>0\}$.
For each $d\ge0$, the set $\RR\cap\R[x]_{\le d}$ is closed in
the coefficient topology. Indeed, if $p_k\to p$ in $\R[x]_{\le d}$
and $p\not\equiv0$ has a nonreal zero, then by Rouch\'e's theorem
so does $p_k$ for all sufficiently large $k$.

Suppose $\Phi(\bs)$ is real-rooted for all $\bs\in S$. When can
we conclude that $\Phi(\uu)$ is real-rooted for all $\uu\in[0,1]^n$?
By \eqref{eq:weights}, if $\sum_{j\in J}w_j(\uu)=0$, then
$\Phi(\uu)\equiv0$. The hypothesis on $\zeta$
in the following theorem says that this is the only way in which
$\Phi(\uu)(\zeta)$ can vanish.

\begin{theorem}\label{thm:multi}
Let $\Phi:[0,1]^n\to\R[x]$ be symmetric and multiaffine. Suppose
that $\Phi(\bs)\in\RR$ for every $\bs\in S$ and that there exists
$\zeta\in\mathbb H$ such that for every $\uu\in[0,1]^n$,
\[
 \sum_{j\in J}w_j(\uu)>0\quad\Longrightarrow\quad
 \Phi(\uu)(\zeta)\ne0.
\]
Then $\Phi(\uu)\in\RR$ for every $\uu\in[0,1]^n$.
Moreover, every multiple real zero of a nonzero polynomial
$\Phi(\uu)$, $\uu\in[0,1]^n$, is a multiple zero of some
nonzero polynomial $\Phi(\bs)$ with $\bs\in S$.
\end{theorem}

In a problem on sums of independent Bernoulli random variables,
Chebyshev~\cite[Section~2]{Chebyshev1846} chose a maximizer with as
many coordinates as possible at the endpoints and then varied two
coordinates with distinct interior values. As in the proof of
Ait-Haddou and Mazure~\cite[Theorem~3.1, pp.~144--146]{AitMazure2018},
we consider the joint range of two functions of these coordinates.
Here the two functions are the coefficients of the remainder upon
division by a monic quadratic.

\begin{proof}
For $\uu\in[0,1]^n$ let $p_{\uu}=\Phi(\uu)$. Notice that if
$f\in\R[x]$ is nonzero and $z\in\mathbb C$, then
$(x-z)(x-\overline z)$ divides $f$ if and only if $z$ is a
nonreal zero or a multiple real zero of $f$. Thus it suffices to
prove the following claim.

Let $q$ be a monic quadratic which is nonnegative on $\R$.
If $q$ divides a nonzero polynomial $p_{\uu}$ for some
$\uu\in[0,1]^n$, then $q$ divides a nonzero polynomial $p_{\bs}$
for some $\bs\in S$.

By \eqref{eq:weights} and the hypothesis on $\zeta$,
\begin{equation}\label{eq:nonzero}
 p_{\vv}\not\equiv0\quad\Longleftrightarrow\quad
 \sum_{j\in J}w_j(\vv)>0\quad\Longleftrightarrow\quad
 p_{\vv}(\zeta)\ne0,\qquad \vv\in[0,1]^n.
\end{equation}
Indeed, if the sum is zero then $p_{\vv}\equiv0$ by
\eqref{eq:weights}, and if it is positive then $p_{\vv}(\zeta)\ne0$
by hypothesis.

Fix a monic quadratic $q$ nonnegative on $\R$ and a point
$\uu_0\in[0,1]^n$ such that $p_{\uu_0}\not\equiv0$ and
$q\mid p_{\uu_0}$. Let
\[
 q_\lambda(x)=(1-\lambda)q(x)+\lambda(x-\zeta)(x-\overline\zeta),
 \qquad 0\le\lambda\le1,
\]
and let
\[
 E=\{\lambda\in[0,1]:q_\lambda \text{ divides } p_{\vv}
      \text{ for some }\vv\in[0,1]^n\text{ with }p_{\vv}\not\equiv0\}.
\]
Clearly $0\in E$, and $1\notin E$ by \eqref{eq:nonzero}.
We shall prove that $E$ has a largest element $\lambda_*$ and
that $q_{\lambda_*}$ divides a nonzero polynomial $p_{\bs}$ for
some $\bs\in S$. Since $p_{\bs}$ is real-rooted and $q_\lambda$
has no real zeros for $\lambda>0$, this will imply that
$\lambda_*=0$ and hence that $q$ divides $p_{\bs}$.

Let us first prove that $E$ is closed. Let $(\lambda_\ell)_{\ell\ge1}$
be a sequence in $E$ converging to $\lambda$. For each $\ell$ choose
$\uu_\ell\in[0,1]^n$ such that $p_{\uu_\ell}\not\equiv0$ and
$q_{\lambda_\ell}\mid p_{\uu_\ell}$. By passing to a subsequence
we may assume that $\uu_\ell\to\uu$. Since the degrees of the
$p_{\uu_\ell}$ are bounded by \eqref{eq:weights}, it follows by
continuity of the remainder upon division by a monic quadratic
that $q_\lambda\mid p_{\uu}$. Hence $\lambda\in E$ unless
$p_{\uu}\equiv0$.

Suppose now that $p_{\uu}\equiv0$. We want to normalize the
polynomials $p_{\uu_\ell}$ so as to obtain a nonzero limit.
Let $w_{\ell,j}=w_j(\uu_\ell)$ and $W_\ell=\sum_{j\in J}w_{\ell,j}$.
By \eqref{eq:nonzero}, $W_\ell>0$ and $W_\ell\to0$. Passing to a
further subsequence we may assume that $w_{\ell,j}/W_\ell\to c_j$
for each $j\in J$. Hence
\[
 \frac{p_{\uu_\ell}}{W_\ell}\longrightarrow Q=\sum_{j\in J}c_jP_j,
 \qquad c_j\ge0,\quad\sum_{j\in J}c_j=1.
\]
By continuity $q_\lambda\mid Q$. To prove that $Q\not\equiv0$
we shall apply \lemref{lem:segments}. We first show that at most
two of the $c_j$ are positive. If two are positive we shall also
show that their indices are consecutive in $J$.

Since $\sum_{j=0}^n w_j(\uu)=1$, we may choose $h$ such that
$w_h(\uu)>0$. Then $h\notin J$ and $w_{\ell,h}/W_\ell\to\infty$.
Suppose $j<k<h$ with $j,k\in J$.
By \eqref{eq:concavity}, with $\theta=(h-k)/(h-j)$,
\[
 1\ge\frac{w_{\ell,k}}{W_\ell}
 \ge\left(\frac{w_{\ell,j}}{W_\ell}\right)^\theta
     \left(\frac{w_{\ell,h}}{W_\ell}\right)^{1-\theta}.
\]
It follows that $c_j=0$. Similarly $c_j=0$ if $h<k<j$ and
$j,k\in J$. Hence $c_j$ can be positive only if $j$ is the
largest element of $J$ less than $h$ or the smallest element of
$J$ greater than $h$. If both exist, they are consecutive in $J$.

If $c_j=1$ for some $j\in J$, take $\bs=\vv_j$. Otherwise $Q$ is
a convex combination of two polynomials with consecutive indices
in $J$, so we may choose $\bs\in S$ as in \lemref{lem:segments}.
In either case
\[
 \sum_{j\in J}w_j(\bs)>0,\qquad
 Q=\frac{p_{\bs}}{\sum_{j\in J}w_j(\bs)}.
\]
By \eqref{eq:nonzero}, $p_{\bs}(\zeta)\ne0$, so $Q\not\equiv0$.
Since $q_\lambda\mid Q$, we also have $q_\lambda\mid p_{\bs}$.
Thus $\lambda\in E$, which proves that $E$ is closed.

Let $\lambda_*=\max E$. Then $\lambda_*<1$. It remains to prove
that $q_{\lambda_*}$ divides a nonzero $p_{\bs}$ for some $\bs\in S$.
Suppose that no nonzero $p_{\bs}$ with $\bs\in S$ is divisible
by $q_{\lambda_*}$.
Among the tuples $\vv\in[0,1]^n$ for which
$p_{\vv}\not\equiv0$ and $q_{\lambda_*}\mid p_{\vv}$, choose $\uu_*$
with as many coordinates in $\{0,1\}$ as possible. Since $\uu_*\notin S$,
two coordinates of $\uu_*$ have distinct values $\alpha,\beta\in(0,1)$.
Let $\uu_*(s,t)$ be obtained from $\uu_*$ by replacing these coordinates
by $s,t$, respectively.

We claim that $p_{\uu_*(s,t)}\not\equiv0$ for all $(s,t)\in[0,1]^2$.
Indeed, suppose that at most two terms in \eqref{eq:weights}
are nonzero at $\uu_*$. If there are two, their indices are
consecutive in $J$ by \eqref{eq:support}. Hence by
\lemref{lem:segments}, $p_{\uu_*}$ is a positive
multiple of some $p_{\bs}$ with $\bs\in S$. The same is true if
there is only one nonzero term $w_j(\uu_*)P_j$, since we may
then take $\bs=\vv_j$.
But then $q_{\lambda_*}\mid p_{\bs}$, contrary to our assumption.

Hence at least three terms are nonzero at $\uu_*$. By
\eqref{eq:support}, replacing an interior coordinate by $0$ removes
the largest index for which the weight is positive, while replacing
it by $1$ removes the smallest. Replacing it by another value in
$(0,1)$ leaves the set of such indices unchanged. Changing the two
coordinates can therefore remove at most two indices. At least one
nonzero term remains, and the claim follows from \eqref{eq:nonzero}.

By symmetry and multiaffinity,
\[
 p_{\uu_*(s,t)}=A+(s+t)B+stC,\qquad A,B,C\in\R[x].
\]
Let $A_\lambda,B_\lambda,C_\lambda$ be the remainders upon division
of $A,B,C$, respectively, by $q_\lambda$, and let
\[
 G_\lambda(s,t)=A_\lambda+(s+t)B_\lambda+stC_\lambda.
\]
Thus $G_\lambda(s,t)$ is the remainder upon division of
$p_{\uu_*(s,t)}$ by $q_\lambda$. In particular,
$G_{\lambda_*}(\alpha,\beta)\equiv0$.

Suppose that $B_{\lambda_*}$ and $C_{\lambda_*}$ are linearly
independent in $\R[x]_{\le1}$. Then the equation
\[
 A_\lambda+\sigma B_\lambda+\tau C_\lambda\equiv0
\]
has a unique solution $(\sigma(\lambda),\tau(\lambda))$ depending
continuously on $\lambda$ in a neighborhood of $\lambda_*$.
Since $(\sigma(\lambda_*),\tau(\lambda_*))=(\alpha+\beta,\alpha\beta)$,
the polynomial $X^2-\sigma(\lambda)X+\tau(\lambda)$ has two distinct
zeros in $(0,1)$ for all $\lambda$ sufficiently close to
$\lambda_*$. Choose such a $\lambda$ with $\lambda_*<\lambda<1$
and let $s,t$ be the two zeros. Then $G_\lambda(s,t)\equiv0$
and $p_{\uu_*(s,t)}\not\equiv0$. Hence $\lambda\in E$, contrary
to the maximality of $\lambda_*$.

Hence $B_{\lambda_*}$ and $C_{\lambda_*}$ are linearly dependent.
Since $G_{\lambda_*}(\alpha,\beta)\equiv0$, the image of
$G_{\lambda_*}$ lies in a linear subspace of $\R[x]_{\le1}$ of
dimension at most one. By continuity, the image of the connected
boundary $\partial([0,1]^2)$ is a line segment or a point. In
particular it contains the line segment joining
$G_{\lambda_*}(0,\beta)$ and $G_{\lambda_*}(1,\beta)$. Since
\[
 G_{\lambda_*}(\alpha,\beta)
   =(1-\alpha)G_{\lambda_*}(0,\beta)+\alpha G_{\lambda_*}(1,\beta)\equiv0,
\]
there is a point $(s,t)\in\partial([0,1]^2)$ for which
$G_{\lambda_*}(s,t)\equiv0$. Thus $q_{\lambda_*}$ divides the
nonzero polynomial $p_{\uu_*(s,t)}$. Since at least one of $s$ and
$t$ is an endpoint, $\uu_*(s,t)$ has more coordinates in $\{0,1\}$
than $\uu_*$, contrary to the choice of $\uu_*$.

This proves that $q_{\lambda_*}$ divides a nonzero $p_{\bs}$ with
$\bs\in S$. Since $p_{\bs}$ is real-rooted, so is $q_{\lambda_*}$.
But for $0<\lambda\le1$ and $x\in\R$ we have
\[
 q_\lambda(x)\ge\lambda|x-\zeta|^2>0.
\]
Hence $\lambda_*=0$ and $q=q_{\lambda_*}$ divides $p_{\bs}$,
as desired.
\end{proof}

In our applications we shall use the following consequence of
\thmref{thm:multi}.

\begin{corollary}\label{cor:sign}
Let $\Phi:I^n\to\R[x]$ be symmetric and multiaffine. Suppose that
there is a $y\in\R$ such that the numbers $\Phi(\vv)(y)$, for
$\vv\in\{a,b\}^n$ with $\Phi(\vv)\not\equiv0$, are all positive
or all negative. If $\Phi(\bs)\in\RR$ for every $\bs\in S_I$, then
$\Phi(\bs)\in\RR$ for every $\bs\in I^n$. Moreover, if $\Phi(\bs)$
has only simple real zeros for every $\bs\in S_I$ with
$\Phi(\bs)\not\equiv0$, then the same holds for every $\bs\in I^n$
with $\Phi(\bs)\not\equiv0$.
\end{corollary}

\begin{proof}
By an affine change of variables we may assume that $I=[0,1]$.
Replacing $\Phi$ by $-\Phi$ if necessary, we may assume that
$P_j(y)>0$ for every $j\in J$. Since $J$ is finite, we may choose
$\zeta\in\mathbb H$ sufficiently close to $y$ that
$\Re\bigl(P_j(\zeta)\bigr)>0$ for every $j\in J$.
By \eqref{eq:weights}, $\Re\bigl(\Phi(\uu)(\zeta)\bigr)>0$ whenever
$\uu\in[0,1]^n$ and $\sum_{j\in J}w_j(\uu)>0$. The result now follows
from \thmref{thm:multi}.
\end{proof}

Notice that if each nonzero $P_j$ has positive leading coefficient,
then $P_j(y)>0$ for all $j\in J$ and all sufficiently large $y$.

\subsection{Constrained extrema}
Applying \corref{cor:sign} to monic quadratics we obtain the
polynomial case of a theorem of Ait-Haddou and Mazure on blossoms.
Recall that the \emph{blossom} of a polynomial $F$ of degree at
most $n$ is the unique symmetric multiaffine function $f:I^n\to\R$
for which $f(t,\ldots,t)=F(t)$ for all $t\in I$
(see \cite[Remark~2.2]{AitMazure2018}).

\begin{corollary}[Ait-Haddou and Mazure {\cite[Theorem~3.1]{AitMazure2018}}]\label{cor:extrema}
Let $f,g:I^n\to\R$ be symmetric and multiaffine, and let $c\in\R$ be
such that
\[
 D_c=\{\bs\in I^n:g(\bs)=c\}
\]
is nonempty. Then the maximum and minimum of $f$ on $D_c$ are
both attained in $D_c\cap S_I$.
\end{corollary}

\begin{proof}
Let $\bs_0\in D_c$ be a point at which $f$ attains its maximum
$M$ on $D_c$. Such a point exists since $D_c$ is compact. For
each positive integer $k$ let
\[
 \Phi_k(\bs)=x^2+2k(g(\bs)-c)x+f(\bs)-M.
\]
Now $\Phi_k$ is symmetric and multiaffine. Since each quadratic
$\Phi_k(\bs)$ is monic, the sign condition in \corref{cor:sign}
holds by the observation following its proof. If $\Phi_k(\bs)$
had positive discriminant for every $\bs\in S_I$, then by
\corref{cor:sign} the polynomial $\Phi_k(\bs_0)=x^2$ would have
two distinct real zeros, a contradiction. Thus for some
$\bs_k\in S_I$ the discriminant of $\Phi_k(\bs_k)$ is nonpositive.
Hence
\[
 0\le k^2(g(\bs_k)-c)^2\le f(\bs_k)-M.
\]
Since $f$ is bounded, $g(\bs_k)\to c$. By compactness of $S_I$
we may assume, after passing to a subsequence, that
$\bs_k\to\bs_*\in S_I$. Hence $g(\bs_*)=c$ and $f(\bs_*)\ge M$,
so that $f(\bs_*)=M$. Applying the same argument to $-f$ proves
the assertion about the minimum.
\end{proof}

Conversely, \corref{cor:extrema} implies the assertion about simple
zeros in \corref{cor:sign} for quadratics with positive leading
coefficients. Indeed, suppose that $p_{\bs}=\Phi(\bs)$ is such a
quadratic for every $\bs\in I^n$ and has two distinct real zeros for
every $\bs\in S_I$. Fix $\bs_0\in I^n$ and let $t$
be the unique zero of $p'_{\bs_0}$. The functions
$\bs\mapsto p_{\bs}(t)$ and $\bs\mapsto p'_{\bs}(t)$ are symmetric
and multiaffine. Hence the maximum of $p_{\bs}(t)$ subject to
$p'_{\bs}(t)=0$ is attained at some $\bs_*\in S_I$. Since $t$ lies
strictly between the zeros of $p_{\bs_*}$, we have
$p_{\bs_0}(t)\le p_{\bs_*}(t)<0$. Thus $p_{\bs_0}$ has two distinct
real zeros.

Taking $g(\bs)=s_1+\cdots+s_n$ in \corref{cor:extrema} gives
Hoeffding's result~\cite[Corollary~2.1]{Hoeffding1956}. For a
probabilistic formulation of \corref{cor:extrema}, see
Arnosti and Ma~\cite[Theorem~4]{ArnostiMa2023}.

\section{Preservers of compact intervals}\label{sec:compact}

Throughout the remainder of the paper $m$ is a nonnegative integer
and $T:\R[x]_{\le m}\to\R[x]$ is a real linear operator. For
$\Omega\subseteq\R$ let $\PP(\Omega)$ denote the set of all
polynomials in $\RR(\Omega)$ with positive leading coefficient,
together with the identically zero polynomial.

We first consider polynomials of degree $m$ with zeros in a
compact interval. In part {\rm(i)} of the following theorem we
also require that the leading coefficients of $f$ and $T(f)$
have the same sign whenever $T(f)\not\equiv0$.

\begin{theorem}\label{thm:compact}
Let $I=[a,b]$ and let $\Omega\subseteq\R$.
\begin{enumerate}
\item[{\rm (i)}] We have $T(f)\in\PP(\Omega)$ for every monic
$f\in\RR(I)$ of degree $m$ if and only if
\[
 T\bigl((x-a)^i(x-b)^j(x-s)^k\bigr)\in\PP(\Omega),
 \qquad s\in I,\quad i+j+k=m.
\]
\item[{\rm (ii)}] Suppose that $\Omega\subsetneq\R$. Then
$T(f)\in\RR(\Omega)$ for every $f\in\RR(I)$ of degree $m$ if
and only if
\[
 T\bigl((x-a)^i(x-b)^j(x-s)^k\bigr)\in\RR(\Omega),
 \qquad s\in I,\quad i+j+k=m.
\]
\item[{\rm (iii)}] We have $T(f)\in\RR$ for every $f\in\RR(I)$
of degree $m$ if and only if
\[
 T\bigl((x-a)^i(x-b)^j(x-s)^k(x-t)^\ell\bigr)\in\RR,
 \qquad s,t\in I,\quad i+j+k+\ell=m.
\]
\end{enumerate}
\end{theorem}

\subsection{Prescribed sets of zeros}
Let us first prove parts {\rm(i)} and {\rm(ii)} of
\thmref{thm:compact}. We may assume that $m\ge1$. For
$\uu=(u_1,\ldots,u_m)\in[0,1]^m$ let
\[
 \Phi(\uu)=T\left(\prod_{i=1}^m
       \bigl((1-u_i)(x-a)+u_i(x-b)\bigr)\right).
\]
This is the function $\Phi$ in the introduction after the affine
change of variables $s_i=(1-u_i)a+u_i b$, $1\le i\le m$.
Clearly $\Phi$ is symmetric and multiaffine. As $\uu$ ranges over
$[0,1]^m$, the products range over all monic polynomials of degree
$m$ with zeros in $I$. If we restrict $\uu$ to $S=S_{[0,1]}$, we
obtain precisely the polynomials in \eqref{eq:intro-products}.

With the notation of Section~\ref{sec:multi} we have
\[
 P_j=\Phi(\vv_j)=T\bigl((x-a)^{m-j}(x-b)^j\bigr),
 \qquad 0\le j\le m.
\]
The polynomials $(x-a)^{m-j}(x-b)^j$, $0\le j\le m$, form a basis
of $\R[x]_{\le m}$, since they vanish to different orders at $a$.
Hence the $P_j$ span the range of $T$. Conversely, by
\eqref{eq:weights} every symmetric multiaffine function from
$[0,1]^m$ to $\R[x]$ is of this form for a unique $T$.
As before, let $J=\{j:P_j\not\equiv0\}$.

Suppose $y\in\R$ is not a zero of any nonzero polynomial
$\Phi(\bs)$, $\bs\in S$. To apply \corref{cor:sign} we want to
conclude that all the numbers $P_j(y)$, $j\in J$, have the same
sign. The following lemma shows that this is indeed the case if
$T$ has rank at least two. We state the lemma for an arbitrary
linear functional in place of evaluation at $y$. Notice that
\eqref{eq:weights} and \lemref{lem:segments} hold, with the same
proofs, for functions with values in a real vector space.

\begin{lemma}\label{lem:omitted}
Let $V$ be a real vector space, let $\Phi:[0,1]^m\to V$ be
symmetric and multiaffine, and let $\ell:V\to\R$ be linear.
Let $P_j=\Phi(\vv_j)$ for $0\le j\le m$ and $J=\{j:P_j\ne0\}$.
The following two conditions are equivalent.
\begin{enumerate}
\item[{\rm (i)}] $\ell(\Phi(\uu))\ne0$ whenever $\uu\in[0,1]^m$
and $\Phi(\uu)\ne0$.
\item[{\rm (ii)}] $\ell(\Phi(\bs))\ne0$ whenever $\bs\in S$
and $\Phi(\bs)\ne0$.
\end{enumerate}
If the span of $P_0,\ldots,P_m$ has dimension at least two, then
{\rm(i)} and {\rm(ii)} are also equivalent to the following condition.
\begin{enumerate}
\item[{\rm (iii)}] The numbers $\ell(P_j)$, $j\in J$, are all positive
or all negative.
\end{enumerate}
\end{lemma}

\begin{proof}
Clearly {\rm(i)} implies {\rm(ii)}. If the span of $P_0,\ldots,P_m$
has dimension at most one, the converse follows from
\eqref{eq:weights}, since every nonzero value of $\Phi$ is a
nonzero multiple of some $P_j$ and $\vv_j\in S$.

Suppose now that the span has dimension at least two. Since
{\rm(iii)} implies {\rm(i)} by \eqref{eq:weights}, it remains to
prove that {\rm(ii)} implies {\rm(iii)}. Assume {\rm(ii)} and
arrange the $P_j$, $j\in J$, in increasing order of $j$. Divide
this sequence into maximal blocks of proportional vectors. There
are at least two such blocks.

Consider two successive blocks. It suffices to prove that the
numbers $\ell(P_j)$ in these two blocks all have the same sign. Let $P_h$
be the first vector of the second block and let $P_i$ be any
vector in the first block. Then $P_i$ and $P_h$ are linearly
independent and $P_j$ is a multiple of $P_i$ for all $i<j<h$.
By \lemref{lem:segments},
\[
 \Phi((1-t)\vv_i+t\vv_h)=a_i(t)P_i+t^{h-i}P_h,
 \qquad 0\le t\le1,
\]
for some real polynomial $a_i$. The right-hand side equals $P_i$
at $t=0$ and is nonzero for $0<t\le1$ by linear independence.
Since the segment joining $\vv_i$ and $\vv_h$ lies in $S$, it
follows from {\rm(ii)} that $\ell(\Phi((1-t)\vv_i+t\vv_h))$
does not vanish on $[0,1]$. Hence $\ell(P_i)$ has the same sign
as $\ell(P_h)$ for each $P_i$ in the first block.

Now let $P_k$ be the last vector of the first block and let $P_j$
be any vector in the second block. In the expansion of
$\Phi((1-t)\vv_k+t\vv_j)$ in \lemref{lem:segments}, the coefficient
of $P_k$ is $(1-t)^{j-k}$ and all the remaining terms are multiples
of $P_j$. Since $P_k$ and $P_j$ are linearly independent, the sum is
nonzero for $0\le t<1$, and at $t=1$ it equals $P_j$. Hence by
{\rm(ii)} $\ell(P_j)$ has the same sign as $\ell(P_k)$.
This proves {\rm(iii)}.
\end{proof}

Returning to $V=\R[x]$, let $Z_{\R}(P)$ denote the set of real
zeros of $P$. Applying \lemref{lem:omitted}{\rm(i)} and {\rm(ii)}
with $\ell(P)=P(y)$ for each $y\in\R$ gives
\[
 \bigcup_{\substack{\uu\in[0,1]^m\\ \Phi(\uu)\not\equiv0}}Z_{\R}(\Phi(\uu))
 =\bigcup_{\substack{\bs\in S\\ \Phi(\bs)\not\equiv0}}Z_{\R}(\Phi(\bs)).
\]
If $T$ has rank at least two, then by \lemref{lem:omitted}{\rm(iii)}
these sets are equal to
\[
 \left\{y\in\R:\min_{j\in J}P_j(y)\le0\le\max_{j\in J}P_j(y)\right\}.
\]
If $T$ has rank one, all nonzero images have the same zeros.

\begin{proof}[Proof of \thmref{thm:compact}{\rm(i)} and {\rm(ii)}]
We need only prove sufficiency. In either case
$\Phi(\bs)\in\RR(\Omega)$ for all $\bs\in S$. Hence, by the
equality of the two unions above, every real zero of a nonzero
$\Phi(\uu)$, $\uu\in[0,1]^m$, belongs to $\Omega$. It remains to
prove real-rootedness and, in {\rm(i)}, to check the sign of the
leading coefficient.

In {\rm(i)} each $P_j$, $j\in J$, has positive leading coefficient.
By \eqref{eq:weights} so does each nonzero $\Phi(\uu)$. Since
$P_j(y)>0$ for all $j\in J$ and all sufficiently large $y$,
real-rootedness follows from \corref{cor:sign}.

In {\rm(ii)} we may assume that $T$ has rank at least two, since
the $P_j$ belong to $\RR(\Omega)$ and span the range of $T$.
Let $y\in\R\setminus\Omega$. By \lemref{lem:omitted} the numbers
$P_j(y)$, $j\in J$, are all positive or all negative. Again the
result follows from \corref{cor:sign}.
\end{proof}

\subsection{Real-rooted images}
The proof of \thmref{thm:compact}{\rm(ii)} used a point
$y\in\R\setminus\Omega$. To prove \thmref{thm:compact}{\rm(iii)}
we adapt the argument of Riener and Schabert~\cite[Theorem~2.8]{RS}
to polynomials with zeros in a compact interval.

\begin{proof}[Proof of \thmref{thm:compact}{\rm(iii)}]
Suppose that for some monic $f\in\RR(I)$ of degree $m$ the
polynomial $T(f)$ is nonzero and has a nonreal zero $\xi$. We
want to find a monic $p\in\RR(I)$ of degree $m$ with at most two
distinct zeros in $(a,b)$ such that $T(p)\not\equiv0$ and
$T(p)(\xi)=0$. Let
\[
 E=\{p\in\RR(I):p\text{ is monic of degree }m,\ T(p)(\xi)=0\}.
\]
Since $E$ is a closed subset of the image of $I^m$ under the
continuous map $\bs\mapsto\prod_{i=1}^m(x-s_i)$, it is compact.

Denote by $\|q\|$ the Euclidean norm of the coefficient vector
of $q$. Among all $q\in E$ for which $\|T(q)\|^2$ is maximal,
let $p$ be one for which $\|p\|^2$ is maximal. Both maxima
exist by compactness, and $\|T(p)\|\ge\|T(f)\|>0$ since $f\in E$.

We claim that $p$ cannot be the midpoint of two distinct elements
$p_1,p_2$ of $E$. Indeed, suppose that $p=(p_1+p_2)/2$.
Since $p$ maximizes the convex function $q\mapsto\|T(q)\|^2$
on $E$, so do $p_1$ and $p_2$. Hence $\|p_i\|\le\|p\|$ for
$i=1,2$ by the choice of $p$. If $p_1\ne p_2$, then by strict
convexity of $q\mapsto\|q\|^2$ we would have
\[
 \|p\|^2<\tfrac12\bigl(\|p_1\|^2+\|p_2\|^2\bigr)\le\|p\|^2,
\]
a contradiction.

Suppose that $p$ has at least three distinct zeros in $(a,b)$.
Choose three of them, say $\alpha,\beta,\gamma$, and write
\[
 p=Ah,\qquad h(x)=(x-\alpha)(x-\beta)(x-\gamma).
\]
We want to perturb $h$ while keeping $A$ fixed. The equation
$T(Ag)(\xi)=0$ imposes at most two real linear conditions on the
three coefficients of $g\in\R[x]_{\le2}$. Let $g$ be a nonzero
solution. Since the zeros of $h$ are simple
and lie in $(a,b)$, the same holds for $h+\varepsilon g$ and
$h-\varepsilon g$ for all sufficiently small $\varepsilon>0$.
Thus $A(h+\varepsilon g)$ and $A(h-\varepsilon g)$ are distinct
elements of $E$ with midpoint $p$, a contradiction.

Thus $p$ has at most two distinct zeros in $(a,b)$ and
$T(p)\notin\RR$, as desired.
\end{proof}

Let $I'$ be obtained from $I=[a,b]$ by excluding $r$ of its
endpoints. If we replace $I$ by $I'$ in \thmref{thm:compact},
it suffices in parts {\rm(i)} and {\rm(ii)} to consider monic
polynomials of degree $m$ with all zeros in $I'$ and at most
$r+1$ distinct zeros in $(a,b)$. In part {\rm(iii)} the
corresponding bound is $r+2$. Indeed, by linearity it suffices to
consider a monic polynomial $f$ of degree $m$ with all its zeros
in $I'$. By moving each excluded
endpoint slightly into $(a,b)$ we obtain a compact subinterval
of $I'$ containing all the zeros of $f$. Now apply the theorem
to this subinterval, which has exactly $r$ endpoints in $(a,b)$.

\section{Preservers of intervals on polynomials of degree at most \texorpdfstring{$m$}{m}}\label{sec:half}

In \thmref{thm:compact} we required $f$ to have degree $m$.
How do the characterizations change if we allow $f$ to have
degree at most $m$? For $I=[a,b]$ we may simply apply
\thmref{thm:compact} to the restriction of $T$ to $\R[x]_{\le d}$
for each $0\le d\le m$. Thus the conditions on the exponents
become $i+j+k\le m$ in {\rm(i)} and {\rm(ii)}, and
$i+j+k+\ell\le m$ in {\rm(iii)}.

\begin{remark}\label{rem:compact-degrees}
In each of the three parts of \thmref{thm:compact} the condition
in degree $m$ need not imply the corresponding condition in
degree $m-1$.
Let $m\ge1$ and $I=\Omega=[0,1]$. For $f(x)=\sum_{j=0}^m a_jx^j$
let
\[
 T(f)=a_m x(x-1)+f(1)\left(x^2-x+\frac12\right).
\]
If $f$ is monic of degree $m$ with zeros $u_1,\ldots,u_m$ in $I$,
then $s=f(1)=\prod_{j=1}^m(1-u_j)\in[0,1]$. Hence
$T(f)=(1+s)x(x-1)+s/2$ has positive leading coefficient and
both its zeros
\[
 \frac12\left(1\pm\sqrt{\frac{1-s}{1+s}}\right)
\]
belong to $I$. However,
\[
 T(x^{m-1})=x^2-x+\frac12\notin\RR.
\]
\end{remark}

\subsection{The nonpositive half-line}
For $(-\infty,0]$ a single application of \thmref{thm:compact}
in degree $m$ suffices. Indeed, under the following change of
variables a drop in degree corresponds to a zero at $a$.

\begin{lemma}\label{lem:change}
Let $a<b$. The linear operator $B_m^{a,b}$ on $\R[x]_{\le m}$
defined by
\[
 B_m^{a,b}(g)(x)=(x-a)^m g\left(\frac{x-b}{x-a}\right)
\]
maps the nonzero polynomials $g\in\RR((-\infty,0])$ of degree at
most $m$ bijectively onto the polynomials of degree $m$ in
$\RR([a,b])$. For every such $g$, the leading coefficient of
$B_m^{a,b}(g)$ is $g(1)$ and has the same sign as that of $g$.
Moreover, the number of distinct negative zeros of $g$ equals
the number of distinct zeros of $B_m^{a,b}(g)$ in $(a,b)$.
\end{lemma}

\begin{proof}
Since $B_m^{a,b}(x^j)=(x-a)^{m-j}(x-b)^j$ for $0\le j\le m$,
$B_m^{a,b}$ is invertible. Recall the polynomials $H_{\uu}$ of
Section~\ref{sec:multi}. Each nonzero polynomial
$g\in\RR((-\infty,0])$ of degree at most $m$ may be written as
\[
 g(x)=g(1)H_{\uu}(x)=g(1)\prod_{i=1}^m(1-u_i+u_i x),
 \qquad \uu\in[0,1]^m.
\]
Indeed, for each zero $-s$ of $g$, counted with multiplicity,
take $u_i=1/(1+s)$ and set the remaining $u_i$ equal to zero.
Now
\[
 B_m^{a,b}(g)(x)=g(1)\prod_{i=1}^m
              \bigl(x-(1-u_i)a-u_i b\bigr).
\]
As $\uu$ ranges over $[0,1]^m$, the product on the right ranges
over all monic polynomials of degree $m$ with zeros in $[a,b]$.
Notice that $g(1)$ has the same sign as the leading coefficient
of $g$, and that the distinct negative zeros of $g$ correspond
to the distinct values of $u_i$ in $(0,1)$.
\end{proof}

Write $\PP_+=\PP((-\infty,0])$. Thus $\PP_+$ consists of the
real-rooted polynomials with nonnegative coefficients, together
with the zero polynomial.

Applying \thmref{thm:compact} to $T\circ(B_m^{a,b})^{-1}$ we
obtain the following corollary. Indeed, by \lemref{lem:change} the
monic polynomials of degree $m$ with all zeros in $[a,b]$ correspond
under $B_m^{a,b}$ to the polynomials $g\in\PP_+$ of degree at most
$m$ with $g(1)=1$. By linearity we may instead take $g$ monic,
since this amounts to multiplying $g$ by a positive constant.
The distinct zeros of $B_m^{a,b}(g)$ in $(a,b)$ correspond to the
distinct negative zeros of $g$. Hence in parts {\rm(i)} and
{\rm(ii)} it suffices to consider monic polynomials in $\PP_+$ of
degree at most $m$ with at most one distinct negative zero, and
in part {\rm(iii)} at most two.

\begin{corollary}\label{cor:half}
Let $\Omega\subseteq\R$.
\begin{enumerate}
\item[{\rm (i)}] We have $T(f)\in\PP(\Omega)$ for every
$f\in\PP_+$ of degree at most $m$ if and only if
\[
 T\bigl(x^k(x+s)^r\bigr)\in\PP(\Omega),\qquad s\in\R_{\geq 0},\quad k+r\le m.
\]
\item[{\rm (ii)}] Suppose that $\Omega\subsetneq\R$. Then
$T(f)\in\RR(\Omega)$ for every $f\in\RR((-\infty,0])$ of degree
at most $m$ if and only if
\[
 T\bigl(x^k(x+s)^r\bigr)\in\RR(\Omega),\qquad s\in\R_{\geq 0},\quad k+r\le m.
\]
\item[{\rm (iii)}] We have $T(f)\in\RR$ for every
$f\in\RR((-\infty,0])$ of degree at most $m$ if and only if
\[
 T\bigl(x^k(x+s)^r(x+t)^\ell\bigr)\in\RR,
 \qquad s,t\in\R_{\geq 0},\quad k+r+\ell\le m.
\]
\end{enumerate}
\end{corollary}

\begin{remark}\label{rem:degrees}
If we consider only polynomials of degree $m$ on both sides of
\corref{cor:half}, the number of distinct negative zeros allowed
in the test polynomials must in general be increased by one. Applying
\thmref{thm:compact} to $[-b,0]$ for each $b>0$, we see that
two distinct negative zeros suffice in parts {\rm(i)} and
{\rm(ii)}, and three in part {\rm(iii)}.

To see that these bounds are sharp, let $T:\R[x]_{\le3}\to\R[x]$
be defined by
\[
 T(1)=2x+1,\qquad T(x)=T(x^2)=x,\qquad T(x^3)=x^2+2x.
\]
We write $[x^k]f$ for the coefficient of $x^k$ in $f$.
For $p\in\R[x]_{\le3}$ let $q=T(p)$. If $q\notin\RR$, then $q$
is a quadratic with no real zeros. Hence the three numbers
\[
 [x^3]p=[x^2]q,\qquad p(0)=q(0),\qquad -p(1)=q(-1)
\]
are all positive or all negative. Thus $p$ has a zero in each
of $(-\infty,0)$, $(0,1)$ and $(1,\infty)$.

For $f\in\R[x]_{\le3}$ and $g\in\R[x]_{\le2}$ let
\[
 S(f)=T\left((x-2)^3f\left(\frac{1}{x-2}\right)\right),
 \qquad V(g)=S\bigl((5x+3)g\bigr).
\]
If $f\in\PP_+$ is a cubic, the zeros of $(x-2)^3f(1/(x-2))$
are precisely the numbers $2+1/u$, where $u$ ranges over the
negative zeros of $f$. Hence $S(f)\in\RR$ for every cubic
$f\in\PP_+$ with at most two distinct negative zeros.

If $g\in\PP_+$ is a quadratic with at most one distinct negative
zero, then $(5x+3)g$ has at most two, so $V(g)\in\RR$. Since
\[
 V(1)=(x-1)(3x+4),\qquad V(x)=2,\qquad V(x^2)=x-1
\]
and $g$ has nonnegative coefficients, $V(g)$ is positive for
$x>1$. Thus $V(g)\in\PP((-\infty,1])$. However,
\[
\begin{aligned}
 V\bigl((4x+1)(x+2)\bigr)
 &=S\bigl((5x+3)(4x+1)(x+2)\bigr)\\
 &=T\bigl((3x-1)(x+2)(2x-3)\bigr)\\
 &=6(x^2+x+1)\notin\RR.
\end{aligned}
\]
This proves sharpness in parts {\rm(i)} and {\rm(ii)} for $V$
and in part {\rm(iii)} for $S$.
\end{remark}

Taking $\Omega=(-\infty,0]$ in \corref{cor:half}{\rm(i)} we
obtain the following characterization.

\begin{corollary}\label{thm:finite-preserver}
A real linear operator $T:\R[x]_{\le m}\to\R[x]$ preserves
$\PP_+$ if and only if
\[
 T\bigl(x^k(x+s)^r\bigr)\in\PP_+,\qquad s\in\R_{\geq 0},\quad k+r\le m.
\]
\end{corollary}

\subsection{The nonnegative half-line}\label{sec:right}
If $f$ is monic of degree $n$ with zeros in $[0,\infty)$, then
$(-1)^nf(-x)$ is monic with zeros in $(-\infty,0]$. The factor
$(-1)^n$ prevents us from applying \corref{cor:half}{\rm(i)}
directly to the operator $g\mapsto T(g(-x))$. We shall use the
following perturbation of the identity to make the leading
coefficients of the nonzero images of the monomials positive.

\begin{lemma}\label{lem:perturbation}
Let $f_0,\ldots,f_m\in\R[x]_{\le d}$. Suppose that any two
nonzero polynomials among $f_0,\ldots,f_m$ of the same degree
have leading coefficients of the same sign. Suppose further
that each $f_j$ of degree $d$ has positive leading coefficient.
Then there are real linear operators
\[
 A_\varepsilon:\R[x]_{\le d}\longrightarrow\R[x]_{\le d},
 \qquad \varepsilon\ge0,
\]
depending continuously on $\varepsilon$ such that $A_0$ is the
identity, each $A_\varepsilon$ preserves real-rootedness and
\[
 [x^d]A_\varepsilon(f_j)>0
 \qquad\text{whenever }\varepsilon>0\text{ and }f_j\not\equiv0.
\]
\end{lemma}

\begin{proof}
Let $D$ denote differentiation and let $R(p)=x^dp(1/x)$.
If $N=R\circ D\circ R$, then
\[
 N(x^j)=(d-j)x^{j+1},\qquad 0\le j\le d.
\]
Clearly $R$ preserves real-rootedness. To see that $1+tD$
preserves real-rootedness for all $t\in\R$, let $p$ be a
nonconstant real-rooted polynomial. Then
\[
 \frac{p'(z)}{p(z)}=\sum_{\alpha}\frac{1}{z-\alpha}
\]
has strictly negative imaginary part for $z\in\mathbb H$, where
the sum is over the zeros of $p$ counted with multiplicity.
Hence $p+tp'$ has no zero in $\mathbb H$. It follows that
$1+tN=R\circ(1+tD)\circ R$ preserves real-rootedness.

For $0\le r\le d$ let $\sigma_r$ be the common sign of the
leading coefficients of the $f_j$ of degree $d-r$. If none of
the $f_j$ has degree $d-r$, let $\sigma_r=1$. In particular
$\sigma_0=1$. Let
\[
 C_t=\prod_{i=1}^d(1+\sigma_{i-1}\sigma_i t^i N).
\]
Let $f_j$ have degree $d-r$ and leading coefficient $c$. Let us
determine the lowest power of $t$ occurring in $[x^d]C_t(f_j)$.
Since $N(x^k)=(d-k)x^{k+1}$, we must apply $N$ at least $r$ times
to obtain a term of degree $d$. Hence the lowest power of $t$
comes from choosing the term involving $N$ in each of the first
$r$ factors and the identity in the remaining factors. Since
$N^r(x^{d-r})=r!x^d$, the corresponding term is
\[
 c\,r!\prod_{i=1}^r(\sigma_{i-1}\sigma_i t^i)
 =c\,r!\,\sigma_r t^{r(r+1)/2}
 =|c|\,r!\,t^{r(r+1)/2}.
\]
Hence $[x^d]C_t(f_j)>0$ for all sufficiently small $t>0$. Since
there are only finitely many $f_j$, we may choose $\delta>0$ so
that this holds for all nonzero $f_j$ and all $0<t<\delta$.
The lemma now follows by letting
$A_\varepsilon=C_{\delta\varepsilon/(1+\varepsilon)}$.
\end{proof}

Under an additional hypothesis on the polynomials $T(x^j)$ we
may now allow $\Omega=\R$ in \corref{cor:half}{\rm(ii)}.
Since $\RR(\Omega)$ is closed under multiplication by $-1$, we
need only consider $f\in\PP_+$.

\begin{corollary}\label{cor:leading-signs}
Let $\Omega\subseteq\R$. Suppose that whenever two nonzero
polynomials among $T(1),T(x),\ldots,T(x^m)$ have the same degree,
their leading coefficients have the same sign. Then
$T(f)\in\RR(\Omega)$ for every $f\in\PP_+$ of degree at most $m$
if and only if
\[
 T\bigl(x^k(x+s)^r\bigr)\in\RR(\Omega),
 \qquad s\in\R_{\geq 0},\quad k+r\le m.
\]
\end{corollary}

\begin{proof}
We need only prove sufficiency. In view of
\corref{cor:half}{\rm(ii)} we may assume that $\Omega=\R$
and that $T\ne0$. Let $d$ be the largest degree of a nonzero
polynomial among $T(1),\ldots,T(x^m)$. Replacing $T$ by $-T$ if
necessary, we may assume that those of degree $d$ have positive
leading coefficients. Let $Q_j=T(x^j)$ for $0\le j\le m$.

Let $A_\varepsilon$ be as in \lemref{lem:perturbation} applied
to $Q_0,\ldots,Q_m$. For $s\in\R_{\geq 0}$ and $k+r\le m$ the
polynomial $T(x^k(x+s)^r)$ is real-rooted by hypothesis. Hence
for $\varepsilon>0$ the polynomial
\[
 (A_\varepsilon\circ T)\bigl(x^k(x+s)^r\bigr)
 =\sum_{j=0}^r\binom rj s^{r-j}A_\varepsilon(Q_{k+j})
\]
is real-rooted since $A_\varepsilon$ preserves real-rootedness.
Each nonzero summand has degree $d$ and positive leading
coefficient. Thus the sum belongs to $\PP(\R)$ even if all the
summands vanish. It follows from \corref{cor:half}{\rm(i)} that
$A_\varepsilon(T(f))\in\PP(\R)$ for all $f\in\PP_+$ of degree
at most $m$. Letting $\varepsilon\to0$, we conclude that
$T(f)\in\RR$ since $\RR\cap\R[x]_{\le d}$ is closed.
\end{proof}

We can now prove the analogue of \corref{cor:half}{\rm(i)}
for $[0,\infty)$. As we shall see, the cases $r=0$ and $r=1$
alone force the degrees of the nonzero $T(x^j)$ to increase
strictly with $j$.

\begin{theorem}\label{thm:right}
Let $\Omega\subseteq\R$. Then $T(f)\in\PP(\Omega)$ for every
$f\in\PP([0,\infty))$ of degree at most $m$ if and only if
\[
 T\bigl(x^k(x-s)^r\bigr)\in\PP(\Omega),\qquad s\in\R_{\geq 0},\quad k+r\le m.
\]
\end{theorem}

\begin{proof}
We prove sufficiency. We may assume that $T\ne0$. Let $Q_j=T(x^j)$
and let $h$ be the least index for which $Q_h\not\equiv0$.
Taking $r=0$ we see that $Q_j\in\PP(\Omega)$ for all $j$.
Taking $r=1$ we get $Q_{j+1}-sQ_j\in\PP(\Omega)$ for all
$0\le j<m$ and $s\in\R_{\geq 0}$. If $0\le j<m$ and $Q_j\not\equiv0$, then
$Q_{j+1}\not\equiv0$ and $\deg Q_{j+1}>\deg Q_j$, since
otherwise the leading coefficient of $Q_{j+1}-sQ_j$ would be
negative for all sufficiently large $s$.

Let $U(g)=T(g(-x))$. The nonzero polynomials $U(x^j)=(-1)^jQ_j$
have distinct degrees. Moreover,
\[
 U\bigl(x^k(x+s)^r\bigr)=(-1)^{k+r}T\bigl(x^k(x-s)^r\bigr)
 \in\RR(\Omega),\qquad s\in\R_{\geq 0},\quad k+r\le m.
\]
If $f$ is monic of degree $n\le m$ with zeros in $[0,\infty)$,
then $g(x)=(-1)^nf(-x)$ belongs to $\PP_+$. By
\corref{cor:leading-signs}, $(-1)^nT(f)=U(g)\in\RR(\Omega)$.
If $n<h$, then $T(f)\equiv0$. Otherwise $T(f)$ has the same
leading coefficient as $Q_n$, which is positive. Thus
$T(f)\in\PP(\Omega)$. The assertion is immediate for the zero
polynomial, and every nonzero polynomial in $\PP([0,\infty))$ is
a positive multiple of a monic one.
\end{proof}

\subsection{Bounded intervals and half-lines}
Let us collect the results for bounded intervals and half-lines.
Recall that an interval $I$ is proper if $I\ne\R$. Taking
$\Omega=I$ in part {\rm(ii)} gives a characterization of the
linear operators preserving $I$.

\begin{corollary}\label{thm:proper-target}
Let $I$ be a proper interval and let $r$ be the number of boundary
points of $I$ that do not belong to $I$.
\begin{enumerate}
\item[{\rm (i)}] Let $\Omega\subseteq\R$. Then $T(f)\in\PP(\Omega)$
for every $f\in\PP(I)$ of degree at most $m$ if and only if this
holds for every such $f$ that is monic and has at most $r+1$
distinct zeros in the interior of $I$.
\item[{\rm (ii)}] Let $\Omega\subsetneq\R$. Then $T(f)\in\RR(\Omega)$
for every $f\in\RR(I)$ of degree at most $m$ if and only if this
holds for every such $f$ that is monic and has at most $r+1$
distinct zeros in the interior of $I$.
\item[{\rm (iii)}] We have $T(f)\in\RR$ for every $f\in\RR(I)$ of
degree at most $m$ if and only if this holds for every such $f$
that is monic and has at most $r+2$ distinct zeros in the
interior of $I$.
\end{enumerate}
\end{corollary}

\begin{proof}
Suppose first that $I$ is closed. For a compact interval apply
\thmref{thm:compact} in each degree. For a closed half-line we
may assume by translation that the endpoint is zero. For
$(-\infty,0]$ all three assertions follow from \corref{cor:half}.
For $[0,\infty)$ part {\rm(i)} is \thmref{thm:right}, and
parts {\rm(ii)} and {\rm(iii)} follow by applying the corresponding
parts of \corref{cor:half} to $g\mapsto T(g(-x))$.

Suppose now that $r>0$. By linearity it suffices to consider a
monic polynomial $f$ of degree at most $m$ with all its zeros in
$I$. Since $f$ has only finitely many zeros, we may move each of
the $r$ omitted boundary points
slightly into $I$ and obtain a closed interval $I'\subseteq I$
containing all the zeros of $f$. Now apply the first part of the
proof to $I'$. Since exactly $r$ boundary points of $I'$ lie in
the interior of $I$, we need only consider polynomials with at most
$r+1$ distinct zeros in the interior of $I$ in {\rm(i)} and
{\rm(ii)}, and at most $r+2$ in {\rm(iii)}.
\end{proof}

\begin{remark}\label{rem:omitted-point}
Let $I$ be a proper closed interval. The bound in
\corref{thm:proper-target}{\rm(iii)} may be reduced from two
distinct interior zeros to one if there is a real number $y$
which is not a zero of any nonzero image $T(f)$, where
$f\in\RR(I)$ has degree at most $m$. In fact, it suffices to
impose this condition on those $f$ with at most one distinct
zero in the interior of $I$. This follows from
\corref{thm:proper-target}{\rm(ii)} with $\Omega=\R\setminus\{y\}$.
\end{remark}

The following consequence of \corref{thm:proper-target}{\rm(i)}
also applies when $I=\R$.

\begin{corollary}\label{cor:positive-three-zeros}
Let $I$ be an interval and let $\Omega\subseteq\R$.
Then $T(f)\in\PP(\Omega)$ for every $f\in\PP(I)$ of degree at most
$m$ if and only if this holds for every such $f$ that is monic
and has at most three distinct zeros. If $I$ is unbounded, two
distinct zeros suffice.
\end{corollary}

\begin{proof}
Every finite subset of $I$ is contained in a compact subinterval
of $I$. If $I$ is unbounded, we may instead take a closed half-line
contained in $I$. In either case apply \corref{thm:proper-target}{\rm(i)}
to the resulting closed interval.
\end{proof}

\section{Preservers of the real line}\label{sec:real-images}

The proof of the following proposition shows that if $T$ has
rank at least two, then we may prescribe a real zero of $T(f)$.
That is, for each $y\in\R$ there is a real-rooted polynomial $f$
of degree at most $m$ for which $T(f)\not\equiv0$ and $T(f)(y)=0$.

\begin{proposition}\label{prop:rank}
Let $\Omega\subsetneq\R$. Then $T(f)\in\RR(\Omega)$ for every
$f\in\RR$ of degree at most $m$ if and only if the range of $T$
is spanned by a single polynomial in $\RR(\Omega)$, possibly zero.
\end{proposition}

\begin{proof}
To prove necessity, suppose that $T$ maps $\RR\cap\R[x]_{\le m}$
into $\RR(\Omega)$. If $T$ has rank at least two, let $d$ be
the least integer for which the restriction of $T$ to $\R[x]_{\le d}$
has rank two. Its restriction to $\R[x]_{\le d-1}$ has rank one.
Since the powers $(x-t)^{d-1}$, $t\in\R$, span $\R[x]_{\le d-1}$,
we may choose $p=(x-t)^{d-1}$ such that $T(p)\not\equiv0$.
Now $T(p)$ spans the image of $\R[x]_{\le d-1}$, and adjoining
$xp$ to $\R[x]_{\le d-1}$ gives a spanning set for $\R[x]_{\le d}$.
Hence $T(p)$ and $T(xp)$ are linearly independent. Let
$y\in\R\setminus\Omega$
and choose $\alpha,\beta\in\R$, not both zero, so that
$\alpha T(p)(y)+\beta T(xp)(y)=0$. Then $(\alpha+\beta x)p$ has at
most two distinct zeros and belongs to $\RR$, whereas its
image is nonzero and vanishes at $y$, a contradiction.

Thus $T$ has rank at most one. Since the monomials are real-rooted
and span $\R[x]_{\le m}$, the image of some monomial spans the
range and belongs to $\RR(\Omega)$. The converse is immediate.
\end{proof}

We next give an alternative to the characterization of
real-rootedness preservers due to Borcea and the author
\cite[Theorem~2]{BB}.

\begin{theorem}\label{thm:three-zeros}
The operator $T:\R[x]_{\le m}\to\R[x]$ preserves real-rootedness
if and only if
\[
 T\bigl((x-a)^i(x-b)^j(x-c)^k\bigr)\in\RR,
 \qquad a,b,c\in\R,\quad i+j+k=m.
\]
\end{theorem}

In the proof of \thmref{thm:compact}{\rm(iii)} we used the
compactness of the set of monic polynomials of degree $m$ with
zeros in $[a,b]$. For $m\ge1$ we lose compactness if we allow
the zeros to range over $\R$. We recover compactness by allowing
the degree to be at most $m$ and prescribing the value of the
polynomial at $\mathrm i=\sqrt{-1}$. This imposes two real linear
conditions in place of one and accounts for the additional zero.

\begin{proof}
Suppose that for some $f\in\RR$ of degree at most $m$ the
polynomial $T(f)$ is nonzero and has a nonreal zero $\xi$. Let
\[
 E=\{p\in\RR\cap\R[x]_{\le m}:p(\mathrm i)=f(\mathrm i),\
                                      T(p)(\xi)=0\}.
\]
Since $f$ is nonzero and real-rooted, $f(\mathrm i)\ne0$.
In particular, no element of $E$ is identically zero.

To see that $E$ is compact, write each $q\in E$ as
\[
 q(x)=c\prod_{j=1}^m(a_jx+b_j),\qquad c=\pm|f(\mathrm i)|,\quad
 a_j,b_j\in\R,\quad a_j^2+b_j^2=1.
\]
Indeed, normalize each real linear factor and insert $m-\deg q$
factors equal to $1$. Since $|a_j\mathrm i+b_j|=1$, we have
$|c|=|q(\mathrm i)|=|f(\mathrm i)|$. These products form a compact
set as the continuous image of a two-point set times $m$ unit
circles. Since every such product is real-rooted, $E$ is the closed
subset defined by $q(\mathrm i)=f(\mathrm i)$ and $T(q)(\xi)=0$.

As in the proof of \thmref{thm:compact}{\rm(iii)}, choose
$p\in E$ of largest norm among the polynomials maximizing
$\|T(q)\|^2$ on $E$. Then $T(p)\not\equiv0$ since $f\in E$ and
$T(f)\not\equiv0$, and the same convexity argument shows that
$p$ cannot be the midpoint of two distinct elements of $E$.

Let $u_1,\ldots,u_r$ be the distinct zeros of $p$ and write
\[
 p=Ah,\qquad h(x)=\prod_{j=1}^r(x-u_j).
\]
We claim that $r\le3$ and that $r\le2$ if $\deg p<m$. We need
the latter assertion since we may introduce one more distinct
zero when we increase the degree to $m$.

As before we perturb $h$ while keeping $A$ fixed. For
$g\in\R[x]_{\le r}$, both $h+\varepsilon g$ and $h-\varepsilon g$
are real-rooted
for all sufficiently small $\varepsilon>0$, since the zeros of
$h$ are simple. If $\deg p<m$, we may also allow $\deg g=r+1$.
Indeed, each of $h+\varepsilon g$ and $h-\varepsilon g$ then
has a simple real zero near each $u_j$, and the remaining zero
is real since nonreal zeros occur in conjugate pairs.

For $p+\varepsilon Ag$ and $p-\varepsilon Ag$ to belong to $E$
it remains to impose the conditions
\[
 g(\mathrm i)=0,\qquad T(Ag)(\xi)=0.
\]
These are at most four real linear conditions. If $r\ge4$, they
have a nonzero solution in $\R[x]_{\le r}$. If $\deg p<m$ and
$r\ge3$, they have a nonzero solution in $\R[x]_{\le r+1}$.
In either case $p$ is the midpoint of two distinct elements of
$E$, contrary to the choice of $p$. This proves the claim.

If $\deg p=m$, then $p$ is a nonzero scalar multiple of one of
the test polynomials and $T(p)\notin\RR$. If $\deg p<m$, then
$p$ has at most two distinct zeros. Hence
\[
 p_N(x)=p(x)(1-x/N)^{m-\deg p},\qquad N=1,2,\ldots,
\]
has degree $m$ and at most three distinct zeros. Choose $d$ such
that the range of $T$ is contained in $\R[x]_{\le d}$. Since
$\RR\cap\R[x]_{\le d}$ is closed and $T(p_N)\to T(p)\notin\RR$,
we have $T(p_N)\notin\RR$ for all sufficiently large $N$. Dividing
$p_N$ by its leading coefficient now gives the desired monic
polynomial.
\end{proof}

The operator $T$ in \hyperref[rem:degrees]{Remark~\ref*{rem:degrees}}
shows that in \thmref{thm:three-zeros} we must allow three distinct
zeros even for $m=3$.

\section*{Use of artificial intelligence}
The idea of approaching the classification problem considered in
this paper by reducing the number of distinct zeros occurred to the
author in 2024 upon reading the work of Riener and
Schabert~\cite{RS}. The idea was subsequently pursued with the
assistance of ChatGPT and Codex (OpenAI). These tools were used to
help explore and develop proof strategies, 
construct examples, search the literature and draft the
manuscript. The author 
takes full responsibility for the
contents of the paper.


\begin{thebibliography}{99}

\bibitem{ASW}
M.~Aissen, I.~J.~Schoenberg and A.~M.~Whitney,
\emph{On the generating functions of totally positive sequences~I},
\href{https://doi.org/10.1007/BF02786970}{J.~Analyse Math.
\textbf{2} (1952), 93--103}.

\bibitem{AitMazure2018}
R.~Ait-Haddou and M.-L.~Mazure,
\emph{The fundamental blossoming inequality in Chebyshev spaces---I:
Applications to Schur functions},
\href{https://doi.org/10.1007/s10208-016-9334-8}{Found. Comput. Math.
\textbf{18} (2018), 135--158}.

\bibitem{ArnostiMa2023}
N.~Arnosti and W.~Ma,
\emph{Tight guarantees for static threshold policies in the prophet
secretary problem},
\href{https://doi.org/10.1287/opre.2022.2419}{Oper. Res.
\textbf{71} (2023), 1777--1788}.

\bibitem{BB}
J.~Borcea and P.~Br\"and\'en,
\emph{P\'olya--Schur master theorems for circular domains and their
boundaries}, \href{https://doi.org/10.4007/annals.2009.170.465}{Ann.
of Math. (2) \textbf{170} (2009), 465--492}.

\bibitem{BBInvent}
J.~Borcea and P.~Br\"and\'en,
\emph{The Lee--Yang and P\'olya--Schur programs. I. Linear operators
preserving stability},
\href{https://doi.org/10.1007/s00222-009-0189-3}{Invent. Math.
\textbf{177} (2009), 541--569}.

\bibitem{Branden2006}
P.~Br\"and\'en,
\emph{On linear transformations preserving the P\'olya frequency property},
\href{https://doi.org/10.1090/S0002-9947-06-03856-6}{Trans. Amer. Math.
Soc. \textbf{358} (2006), 3697--3716}.

\bibitem{Branden2015}
P.~Br\"and\'en,
\emph{Unimodality, log-concavity, real-rootedness and beyond},
in \href{https://arxiv.org/abs/1410.6601}{Handbook of Enumerative
Combinatorics} (M.~B\'ona, ed.), CRC Press, Boca Raton, FL, 2015,
437--483.

\bibitem{BC}
P.~Br\"and\'en and M.~Chasse,
\emph{Classification theorems for operators preserving zeros in a strip},
\href{https://doi.org/10.1007/s11854-017-0018-3}{J.~Analyse Math.
\textbf{132} (2017), 177--215}.

\bibitem{Brenti1989}
F.~Brenti,
\emph{Unimodal, log-concave and P\'olya frequency sequences in
combinatorics},
\href{https://doi.org/10.1090/memo/0413}{Mem. Amer. Math. Soc.
\textbf{81} (1989), no.~413}.

\bibitem{Brenti1994}
F.~Brenti,
\emph{Log-concave and unimodal sequences in algebra, combinatorics,
and geometry: an update},
in \href{https://doi.org/10.1090/conm/178/01893}{Jerusalem Combinatorics
'93} (H.~Barcelo and G.~Kalai, eds.), Contemp. Math. \textbf{178},
Amer. Math. Soc., Providence, RI, 1994, 71--89.

\bibitem{Chebyshev1846}
P.~L.~Chebyshev (P.~Tchebichef),
\emph{D\'emonstration \'el\'ementaire d'une proposition g\'en\'erale
de la th\'eorie des probabilit\'es},
\href{https://doi.org/10.1515/crll.1846.33.259}{J.~Reine Angew. Math.
\textbf{33} (1846), 259--267}.

\bibitem{CC2004}
T.~Craven and G.~Csordas,
\emph{Composition theorems, multiplier sequences and complex zero
decreasing sequences},
in \href{https://doi.org/10.1007/1-4020-7951-6_6}{Value Distribution
Theory and Related Topics} (G.~Barsegian, I.~Laine and C.~C.~Yang, eds.),
Adv. Complex Anal. Appl. \textbf{3}, Kluwer, Boston, MA, 2004, 131--166.

\bibitem{Hoeffding1956}
W.~Hoeffding,
\emph{On the distribution of the number of successes in independent
trials},
\href{https://doi.org/10.1214/aoms/1177728178}{Ann. Math. Statist.
\textbf{27} (1956), 713--721}.

\bibitem{IN1987}
A.~Iserles and S.~P.~N{\o}rsett,
\emph{Bi-orthogonality and zeros of transformed polynomials},
\href{https://doi.org/10.1016/S0377-0427(87)80006-7}{J.~Comput. Appl.
Math. \textbf{19} (1987), 39--45}.

\bibitem{IN1990}
A.~Iserles and S.~P.~N{\o}rsett,
\emph{Zeros of transformed polynomials},
\href{https://doi.org/10.1137/0521026}{SIAM J.~Math. Anal.
\textbf{21} (1990), 483--509}.

\bibitem{INS1991}
A.~Iserles, S.~P.~N{\o}rsett and E.~B.~Saff,
\emph{On transformations and zeros of polynomials},
\href{https://doi.org/10.1216/rmjm/1181073012}{Rocky Mountain J.~Math.
\textbf{21} (1991), 331--357}.

\bibitem{IS1989}
A.~Iserles and E.~B.~Saff,
\emph{Zeros of expansions in orthogonal polynomials},
\href{https://doi.org/10.1017/S0305004100077938}{Math. Proc. Cambridge
Philos. Soc. \textbf{105} (1989), 559--573}.

\bibitem{Leake2022}
J.~Leake,
\emph{A representation theoretic explanation of the Borcea--Br\"and\'en
characterization},
\href{https://doi.org/10.1007/s00209-021-02825-4}{Math. Z.
\textbf{300} (2022), 1359--1400}.

\bibitem{PS1914}
G.~P\'olya and I.~Schur,
\emph{\"Uber zwei Arten von Faktorenfolgen in der Theorie der
algebraischen Gleichungen},
\href{https://doi.org/10.1515/crll.1914.144.89}{J.~Reine Angew. Math.
\textbf{144} (1914), 89--113}.

\bibitem{RS}
C.~Riener and R.~Schabert,
\emph{Linear slices of hyperbolic polynomials and positivity of
symmetric polynomial functions},
\href{https://doi.org/10.1016/j.jpaa.2023.107552}{J.~Pure Appl.
Algebra \textbf{228} (2024), 107552}.

\bibitem{Stanley1989}
R.~P.~Stanley,
\emph{Log-concave and unimodal sequences in algebra, combinatorics,
and geometry},
\href{https://doi.org/10.1111/j.1749-6632.1989.tb16434.x}{Ann. New York
Acad. Sci. \textbf{576} (1989), 500--535}.

\bibitem{Wagner1992}
D.~G.~Wagner, \emph{Total positivity of Hadamard products},
\href{https://doi.org/10.1016/0022-247X(92)90261-B}{J.~Math. Anal.
Appl. \textbf{163} (1992), 459--483}.
\end{thebibliography}
\end{document}